\documentclass[11pt]{article}%
\usepackage{amsmath}
\usepackage{amsfonts}
\usepackage{amssymb}
\usepackage{graphicx}%
\providecommand{\U}[1]{\protect\rule{.1in}{.1in}}
\newtheorem{theorem}{Theorem}[section]
\newtheorem{corollary}[theorem]{Corollary}
\newtheorem{definition}[theorem]{Definition}
\newtheorem{example}[theorem]{Example}
\newtheorem{lemma}[theorem]{Lemma}
\newtheorem{proposition}[theorem]{Proposition}
\newtheorem{remark}[theorem]{Remark}
\newenvironment{proof}[1][Proof]{\noindent\textbf{#1.} }{\ \rule{0.5em}{0.5em}\medskip}
\begin{document}

\title{The Serre property for Leavitt path algebras of arbitrary graphs}
\author{Kulumani M. Rangaswamy\\{\small Department of Mathematics, University of Colorado, Colorado Springs,
CO 80918, USA}\\{\small E-mail: kmranga@gmail.com}\\\textit{Dedicated to Professor Jean-Pierre Serre on the occasion of his 100th
birthday}}
\date{}
\maketitle

{\renewcommand{\thefootnote}{}%
\footnotetext{\hspace{-1.8em}\textit{2020 Mathematics Subject
Classification:} 16S88; 16D40; 19A49.\\[2pt]
}}

\begin{abstract}
A ring with identity has the Serre property if every finitely generated
projective module is free. Hazrat and the author determined the Leavitt path
algebras of finite graphs with this property. We extend this to arbitrary
graphs. As such algebras need not be unital, we define the Serre property for
rings with local units via $U$-free modules, imposing the condition for every
set of local units. For graphs with finitely many vertices, the property
forces the graph to be finite. For graphs with infinitely many vertices, it
holds exactly when the algebra is purely infinite simple with zero
Grothendieck group.
\end{abstract}

\section{Introduction}

In 1955, in his foundational paper \textit{Faisceaux alg\'{e}briques
coh\'{e}rents} \cite{Se}, J.-P. Serre asked whether every finitely generated
projective module over a polynomial ring $k[x_{1},\ldots,x_{n}]$, where $k$ is
a field and $n\geq2$, is free. The question was motivated by the analogy
between projective modules and vector bundles: finitely generated projective
modules over $k[x_{1},\ldots,x_{n}]$ correspond to algebraic vector bundles
over affine $n$-space, and freeness corresponds to triviality of the bundle.
The case $n=2$ was answered in the affirmative by one of the author's mentors,
C.S. Seshadri, in 1958 \cite{Se2}, but the general case remained open until
1976, when Quillen and Suslin \cite{Q, S}, simultaneously but independently,
settled Serre's question in the affirmative for all $n\geq2$. We say that a
ring $R$ with identity has the \emph{Serre property} if every finitely
generated projective left (equivalently, right) $R$-module is free. For a
field $K$ and a graph $E$, the Leavitt path algebra $L_{K}(E)$ (see \cite{AAS,
AA1}) is a natural place to test this property: it contains the Leavitt
algebras $L(1,n)$, the universal rings of module type $(1,n)$ constructed by
Leavitt \cite{L}, and the monoid of finitely generated projective $L_{K}%
(E)$-modules is described explicitly by the graph \cite{AMP, AG}.

In \cite{HR} it was shown that, for a \emph{finite} graph $E$, the Serre
property singles out a very small class of Leavitt path algebras:

\begin{theorem}
[{\cite[Theorem 3.4]{HR}}]\label{HR}Let $E$ be a finite graph and $K$ a field.
Then $L_{K}(E)$ has the Serre property if and only if $L_{K}(E)\cong K$, or
$L_{K}(E)\cong K[x,x^{-1}]$, or $L_{K}(E)$ is purely infinite simple and
$(K_{0}(L_{K}(E)),[L_{K}(E)])\cong(\mathbb{Z}/n\mathbb{Z},\bar{1})$ for some
$n\geq1$.
\end{theorem}

In this paper we describe the Leavitt path algebras of \emph{arbitrary} graphs
having the Serre property. Two issues arise. First, a graph with finitely many
vertices may have infinite emitters, so that $L_{K}(E)$ is unital but Theorem
\ref{HR} does not apply directly. Second, if $E^{0}$ is infinite, then
$L_{K}(E)$ has no identity and is not finitely generated as a left module over
itself. Under the classical definition a free module is a direct sum of copies
of $L_{K}(E)$, so every nonzero free module is infinitely generated, and no
nonzero finitely generated projective $L_{K}(E)$-module can be free. So the
classical definition of freeness needs to be modified.

For rings $R$ with local units, the concept of a $U$-free module was
introduced in \cite{ARS}, where $U$ is a set of idempotents in $R$. In the
definition of a $U$-free module the idempotents $u_{i}$ are allowed to be
arbitrary, and we show in Proposition \ref{allfree} that with this freedom
\emph{every} finitely generated projective module over \emph{every} Leavitt
path algebra is $U$-free. For a unital ring, being $U$-free in this sense is
much weaker than being free (already $M_{2}(K)\cong L_{K}(\bullet
\rightarrow\bullet)$ shows this). We therefore propose the following
definition (Definition \ref{SerreDef}): a ring $R$ with local units has the
Serre property if, for \emph{every} set of local units $U$ of $R$, every
finitely generated projective left $R$-module is isomorphic to $\bigoplus
_{i=1}^{k}Ru_{i}$ with all $u_{i}\in U$. Since every set of local units of a
unital ring contains $1$, this agrees with the classical definition for unital
rings (Proposition \ref{unitalcase}). Our main result is:

\begin{theorem}
\label{main}Let $E$ be an arbitrary graph and $K$ a field. Then $L_{K}(E)$ has
the Serre property if and only if one of the following holds:

\begin{enumerate}
\item[(i)] $E$ is a finite graph (that is, $E^{0}$ and $E^{1}$ are both
finite), and $L_{K}(E)\cong K$, or $L_{K}(E)\cong K[x,x^{-1}]$, or $L_{K}(E)$
is purely infinite simple with $(K_{0}(L_{K}(E)),[L_{K}(E)])\cong%
(\mathbb{Z}/n\mathbb{Z},\bar{1})$ for some $n\geq1$;

\item[(ii)] $E^{0}$ is infinite and $L_{K}(E)$ is purely infinite simple with
$K_{0}(L_{K}(E))=0$.
\end{enumerate}
\end{theorem}

Thus a Leavitt path algebra of a graph with finitely many vertices but
infinitely many edges never has the Serre property (Theorem \ref{finiteE0}),
and in the non-unital case only the analogue of the case $n=1$ of Theorem
\ref{HR} survives. The reason is that, in the absence of an identity, a set of
local units can be built entirely out of idempotents whose classes in $K_{0}$
are prescribed; in the unital case every set of local units contains $1$,
which pins down the class $[1]$. Condition (ii) can be read off from the
graph: it says that $L_{K}(E)$ is purely infinite simple and that the map
$\partial:\mathbb{Z}^{(\mathrm{Reg}(E))}\rightarrow\mathbb{Z}^{(E^{0})}$,
$\partial(x_{w})=z_{w}-\sum_{s(e)=w}z_{r(e)}$, is surjective (Corollary
\ref{graphical}; the notation is explained in Section 2.2).

The paper is organized as follows. Section 2 collects the preliminaries; in
Section 2.3 we discuss $U$-free modules and propose the definition of the
Serre property for rings with local units. Section 3 treats graphs with
finitely many vertices, and Section 4 treats graphs with infinitely many
vertices. The proof of Theorem \ref{main}, examples and some remarks are in
Section 5.

\section{Preliminaries}

\subsection{Graphs and Leavitt path algebras}

A (directed) graph $E=(E^{0},E^{1},r,s)$ consists of a set $E^{0}$ of
vertices, a set $E^{1}$ of edges and maps $r,s:E^{1}\rightarrow E^{0}$. No
restriction is placed on the cardinalities of $E^{0}$, $E^{1}$ or $s^{-1}(v)$.
A vertex $v$ is a \emph{sink} if $s^{-1}(v)=\emptyset$, an \emph{infinite
emitter} if $s^{-1}(v)$ is infinite, and \emph{regular} otherwise. We write
$\mathrm{Reg}(E)$ for the set of regular vertices and $\mathrm{Sing}%
(E)=E^{0}\setminus\mathrm{Reg}(E)$. The graph $E$ is \emph{row-finite} if it
has no infinite emitters, and \emph{finite} if $E^{0}$ and $E^{1}$ are finite.
A path $\mu=e_{1}\cdots e_{n}$ has source $s(\mu)=s(e_{1})$ and range
$r(\mu)=r(e_{n})$; vertices are paths of length $0$. A \emph{cycle} is a
closed path $c=e_{1}\cdots e_{n}$, $n\geq1$, with $s(e_{i})\neq s(e_{j})$ for
$i\neq j$; an \emph{exit} of $c$ is an edge $f$ with $s(f)=s(e_{i})$ and
$f\neq e_{i}$ for some $i$. The graph $E$ satisfies \emph{Condition (L)} if
every cycle has an exit. For $v\in E^{0}$, $T(v)$ is the set of ranges of
paths starting at $v$.

A subset $H\subseteq E^{0}$ is \emph{hereditary} if $s(e)\in H$ implies
$r(e)\in H$, and \emph{saturated} if every regular vertex $v$ with
$r(s^{-1}(v))\subseteq H$ lies in $H$. For a hereditary saturated set $H$, a
vertex $v$ is a \emph{breaking vertex} of $H$ if $v\notin H$, $v$ is an
infinite emitter and $0<|s^{-1}(v)\cap r^{-1}(E^{0}\setminus H)|<\infty$.

For a field $K$, the Leavitt path algebra $L_{K}(E)$ is the $K$-algebra
generated by $E^{0}\cup E^{1}\cup\{e^{\ast}:e\in E^{1}\}$ subject to: the
$v\in E^{0}$ are pairwise orthogonal idempotents; $s(e)e=e=er(e)$ and
$r(e)e^{\ast}=e^{\ast}=e^{\ast}s(e)$; $e^{\ast}f=\delta_{e,f}r(e)$ for $e,f\in
E^{1}$ (CK1); and $v=\sum_{e\in s^{-1}(v)}ee^{\ast}$ for every regular vertex
$v$ (CK2). Every element of $L_{K}(E)$ is a $K$-linear combination of
monomials $\mu\nu^{\ast}$ with $\mu,\nu$ paths and $r(\mu)=r(\nu)$, and
$L_{K}(E)$ is $\mathbb{Z}$-graded with $\deg(\mu\nu^{\ast})=|\mu|-|\nu|$. We
use the standard facts from \cite{AAS, AA2, T}: for a hereditary saturated set
$H$ the ideal $I(H)$ generated by $H$ is graded and $I(H)\cap E^{0}=H$; more
generally the graded ideals of $L_{K}(E)$ are in bijection with the admissible
pairs $(H,S)$, where $S$ is a set of breaking vertices of $H$ \cite{T}.
$L_{K}(E)$ is simple if and only if the only hereditary saturated subsets of
$E^{0}$ are $\emptyset$ and $E^{0}$ and $E$ satisfies Condition (L); it is
purely infinite simple if and only if, in addition, every vertex connects to a
cycle \cite{AA1, AA2}. If $E$ is acyclic, then $L_{K}(E)$ is locally
matricial, i.e., a directed union of finite direct sums of finite matrix
algebras over $K$ \cite{AR}.

\subsection{Rings with local units}

A ring $R$ has \emph{a set of local units} $U$ if $U$ is a set of commuting
idempotents of $R$ such that for every finite subset $X\subseteq R$ there is
$u\in U$ with $ux=x=xu$ for all $x\in X$. All modules are unital, i.e.,
$RM=M$. For a finite set $F\subseteq E^{0}$ put
\[
u_{F}=\sum_{v\in F}v.
\]
Every monomial $\mu\nu^{\ast}$ satisfies $u_{F}\mu\nu^{\ast}=\mu\nu^{\ast}%
=\mu\nu^{\ast}u_{F}$ as soon as $s(\mu),s(\nu)\in F$. Hence $\{u_{F}%
:F\subseteq E^{0}$ finite$\}$ is a set of local units of $L_{K}(E)$, and
$L_{K}(E)$ is unital if and only if $E^{0}$ is finite, in which case
$1=\sum_{v\in E^{0}}v$.

\begin{remark}
\label{commuting}Some authors do not require the elements of a set of local
units to commute. All the sets of local units constructed in this paper
consist of pairwise commuting idempotents, so all our results hold with either convention.
\end{remark}

Throughout, graphs are assumed to be nonempty.

For a ring $R$ with local units, $V(R)$ denotes the commutative monoid of
isomorphism classes $[P]$ of finitely generated projective left $R$-modules,
with $[P]+[Q]=[P\oplus Q]$, and $K_{0}(R)$ is the Grothendieck group of
$V(R)$. For $a,b\in V(R)$ write $a\leq b$ if $b=a+c$ for some $c\in V(R)$;
thus $[P]\leq\lbrack Q]$ if and only if $P$ is isomorphic to a direct summand
of $Q$.

Let $v$ be an infinite emitter. For each finite nonempty subset $Z\subseteq
s^{-1}(v)$ put
\[
p_{Z}=v-\sum_{e\in Z}ee^{\ast}.
\]
By (CK1), $p_{Z}$ is an idempotent, and it is nonzero since $f^{\ast}%
p_{Z}f=r(f)$ for any $f\in s^{-1}(v)\setminus Z$.

For every edge $e$ we have $L_{K}(E)ee^{\ast}\cong L_{K}(E)r(e)$: since
$e^{\ast}e=r(e)$ and $ee^{\ast}e=e$, the maps $a\mapsto ae$ and $b\mapsto
be^{\ast}$ are mutually inverse isomorphisms between these two modules.
Combining this with (CK2) at a regular vertex $v$, and with the decompositions
$v=\sum_{e\in Z}ee^{\ast}+p_{Z}$ and $p_{Z}=\sum_{e\in W\setminus Z}ee^{\ast
}+p_{W}$ into pairwise orthogonal idempotents at an infinite emitter $v$, we
see that the relations (a), (b), (c) in the following theorem hold in
$V(L_{K}(E))$. The content of the theorem is that there are no other relations.

\begin{theorem}
[{\cite[Theorem 3.5]{AMP}, \cite[Theorem 4.3]{AG}}]\label{monoid}Let $E$ be an
arbitrary graph and $L=L_{K}(E)$. The monoid $V(L)$ is generated by the
elements $[Lv]$, $v\in E^{0}$, and $[Lp_{Z}]$, where $v$ is an infinite
emitter and $Z$ runs over the finite nonempty subsets of $s^{-1}(v)$. A
complete set of defining relations for $V(L)$ in terms of these generators is:

\begin{enumerate}
\item[(a)] $[Lv]=\sum_{e\in s^{-1}(v)}[Lr(e)]$ for every regular vertex $v$;

\item[(b)] $[Lv]=\sum_{e\in Z}[Lr(e)]+[Lp_{Z}]$ for every infinite emitter $v$
and every finite nonempty $Z\subseteq s^{-1}(v)$;

\item[(c)] $[Lp_{Z}]=\sum_{e\in W\setminus Z}[Lr(e)]+[Lp_{W}]$ for every
infinite emitter $v$ and all finite nonempty $Z\subseteq W\subseteq s^{-1}(v)$.
\end{enumerate}
\end{theorem}

In the computation of $K_{0}(L_{K}(E))$ we use the free abelian groups
$\mathbb{Z}^{(\mathrm{Reg}(E))}$ and $\mathbb{Z}^{(E^{0})}$ (direct sums of
copies of $\mathbb{Z}$ indexed by $\mathrm{Reg}(E)$ and $E^{0}$). For
$w\in\mathrm{Reg}(E)$, $x_{w}$ denotes the vector of $\mathbb{Z}%
^{(\mathrm{Reg}(E))}$ having $1$ in the $w$-coordinate and $0$ elsewhere; for
$v\in E^{0}$, $z_{v}$ denotes the analogous vector of $\mathbb{Z}^{(E^{0})}$.
Define
\[
\partial:\mathbb{Z}^{(\mathrm{Reg}(E))}\rightarrow\mathbb{Z}^{(E^{0})}%
,\qquad\partial(x_{w})=z_{w}-\sum_{e\in s^{-1}(w)}z_{r(e)}.
\]
Thus $\operatorname{im}\partial$ is the subgroup of $\mathbb{Z}^{(E^{0})}$
generated by the elements $z_{w}-\sum_{e\in s^{-1}(w)}z_{r(e)}$,
$w\in\mathrm{Reg}(E)$. Passing to Grothendieck groups in Theorem \ref{monoid},
and using relation (b) to eliminate the generators $[Lp_{Z}]$ (relation (c)
then becomes automatic), we obtain the following well-known description.

\begin{corollary}
\label{K0}For an arbitrary graph $E$, $K_{0}(L_{K}(E))\cong\mathbb{Z}%
^{(E^{0})}/\operatorname{im}\partial$, with $[L_{K}(E)v]$ corresponding to the
class of $z_{v}$.
\end{corollary}

\subsection{$U$-free modules and the Serre property}

The following notion is from \cite{ARS}.

\begin{definition}
\label{Ufree}Let $R$ be a ring with local units and $F$ a left $R$-module.
Suppose there are a subset $B=\{b_{i}:i\in\Lambda\}\subseteq F$ and a family
of idempotents $U=\{u_{i}:i\in\Lambda\}\subseteq R$ with $b_{i}=u_{i}b_{i}$
for every $i$, such that every $x\in F$ can be written uniquely as
$x=\sum_{i\in\Lambda}r_{i}b_{i}$ with $r_{i}\in R$, $r_{i}=r_{i}u_{i}$ and
almost all $r_{i}=0$. Then $F$ is called a \emph{$U$-free} left $R$-module
with \emph{$U$-basis} $B$.
\end{definition}

If $F$ is $U$-free with $U$-basis $\{b_{i}\}$, then $Ru_{i}\rightarrow Rb_{i}%
$, $r\mapsto rb_{i}$, is an isomorphism and $F=\bigoplus_{i\in\Lambda}%
Rb_{i}\cong\bigoplus_{i\in\Lambda}Ru_{i}$. Conversely, $\bigoplus_{i\in
\Lambda}Ru_{i}$ is $U$-free with $U$-basis $\{u_{i}\}$. Thus:

\begin{lemma}
\label{Ufreesum}A left $R$-module is $U$-free if and only if it is isomorphic
to $\bigoplus_{i\in\Lambda}Ru_{i}$ for a family $\{u_{i}\}$ of idempotents of
$R$. A $U$-free module is finitely generated if and only if $\Lambda$ can be
taken finite.
\end{lemma}

If $R$ has an identity and all $u_{i}=1$, then a $U$-free module is just a
free module. We shall use the following results from \cite{ARS}.

\begin{theorem}
[\cite{ARS}]\label{ARSresults}Let $R$ be a ring with local units.

\begin{enumerate}
\item[(a)] (Proposition 2.4) A left $R$-module is projective if and only if it
is projective as a module over the unitization $R^{1}$ of $R$.

\item[(b)] (Lemma 2.15) Every $U$-free left $R$-module is projective.

\item[(c)] (Theorem 2.19) A left $R$-module $P$ is projective if and only if
$P$ is a direct summand of a $U$-free left $R$-module.
\end{enumerate}
\end{theorem}

We first record that, with arbitrary idempotents allowed, the $U$-free
condition imposes no restriction at all on Leavitt path algebras.

\begin{proposition}
\label{allfree}Let $E$ be an arbitrary graph and $L=L_{K}(E)$. Every finitely
generated projective left $L$-module $P$ is $U$-free. More precisely,
\[
P\cong Lv_{1}\oplus\cdots\oplus Lv_{k}\oplus Lp_{Z_{1}}\oplus\cdots\oplus
Lp_{Z_{m}}%
\]
for vertices $v_{i}$ and idempotents $p_{Z_{j}}$ as in Section 2.2.
\end{proposition}

\begin{proof}
By Theorem \ref{monoid}, $V(L)$ is generated by the classes $[Lv]$ and
$[Lp_{Z}]$, so $[P]$ is the class of a module of the displayed form. Since
$V(L)$ consists of isomorphism classes, $P$ is isomorphic to that module,
which is $U$-free by Lemma \ref{Ufreesum}.
\end{proof}

\begin{example}
\label{M2}Let $E$ be the graph $u\rightarrow w$ with one edge $e$. Then
$L_{K}(E)\cong M_{2}(K)$ and $Lw$ is two-dimensional over $K$. By Proposition
\ref{allfree} (or directly), $Lw$ is $U$-free with $U$-basis $\{w\}$, but $Lw$
is not free, since every free $M_{2}(K)$-module has $K$-dimension divisible by
$4$. Thus $M_{2}(K)$ satisfies the $U$-free condition, while by Theorem
\ref{HR} it does not have the Serre property.
\end{example}

Proposition \ref{allfree} and Example \ref{M2} show that a meaningful analogue
of the Serre property must restrict the idempotents $u_{i}$. The natural
restriction is to require them to come from a set of local units, and to ask
this for all such sets. We propose the following definition.

\begin{definition}
\label{SerreDef}A ring $R$ with local units has the \emph{Serre property} if,
for every set of local units $U$ of $R$, every finitely generated projective
left $R$-module is isomorphic to $Ru_{1}\oplus\cdots\oplus Ru_{k}$ for some
$k\geq0$ and some $u_{1},\ldots,u_{k}\in U$; equivalently, every finitely
generated projective left $R$-module is $U$-free with a finite $U$-basis whose
idempotents lie in $U$.
\end{definition}

\begin{proposition}
\label{unitalcase}Let $R$ be a ring with identity. Then every set of local
units of $R$ contains $1$, and $R$ has the Serre property in the sense of
Definition \ref{SerreDef} if and only if every finitely generated projective
left $R$-module is free.
\end{proposition}

\begin{proof}
If $U$ is a set of local units, applying the definition to $X=\{1\}$ gives
$u\in U$ with $u=u\cdot1=1$. If every finitely generated projective module is
free, it is isomorphic to $R1\oplus\cdots\oplus R1$ with $1\in U$ for every
$U$. Conversely, apply Definition \ref{SerreDef} to the set of local units
$U=\{1\}$.
\end{proof}

\subsection{Purely infinite simple rings}

We recall the concept of a purely infinite simple ring, which we will use in
proving our main theorem. An idempotent $e$ of a ring $R$ is \emph{infinite}
if $Re\cong Re\oplus Y$ for some nonzero module $Y$, equivalently $e$ is
equivalent to a proper subidempotent of itself, and \emph{properly infinite}
if $Re\oplus Re$ is isomorphic to a direct summand of $Re$. A unital ring is
\emph{directly finite} if $xy=1$ implies $yx=1$; clearly $e$ is infinite if
and only if $eRe$ is not directly finite. We refer to \cite{AGP, AA1, AAS} for
the notion of a purely infinite simple ring (with local units). We use the
following facts.

\begin{theorem}
[\cite{AGP}]\label{AGPfacts}Let $R$ be a purely infinite simple ring and $e$ a
nonzero idempotent of $R$. Then $eRe$ is a unital purely infinite simple ring,
$e$ is properly infinite, $V(eRe)\setminus\{0\}$ is a group isomorphic to
$K_{0}(eRe)$, and every element of $V(eRe)\setminus\{0\}$ is the class of a
module $(eRe)f$ with $f$ a nonzero idempotent of $eRe$.
\end{theorem}

The last assertion follows from proper infiniteness: $(eRe)^{n}$ is isomorphic
to a direct summand of $eRe$ for every $n$, so every finitely generated
projective $eRe$-module is isomorphic to a direct summand of $eRe$.

\section{Graphs with finitely many vertices}

In this section $E^{0}$ is finite, so $L=L_{K}(E)$ is unital and, by
Proposition \ref{unitalcase}, the Serre property is the classical one. In
terms of $V(L)$ it says exactly that
\begin{equation}
V(L)=\mathbb{N}\cdot\lbrack L]=\{m[L]:m\geq0\}. \label{cyclic}%
\end{equation}

\begin{theorem}
\label{finiteE0}Let $E$ be a graph with $E^{0}$ finite. Then $L_{K}(E)$ has
the Serre property if and only if $E$ is a finite graph and one of the
conditions of Theorem \ref{HR} holds.
\end{theorem}

\begin{proof}
If $E$ is finite and one of the conditions of Theorem \ref{HR} holds, then
$L_{K}(E)$ has the Serre property by Theorem \ref{HR}. Conversely, let
$L=L_{K}(E)$ have the Serre property. By (\ref{cyclic}), $K_{0}(L)$ is cyclic,
generated by $[L]$.

Recall that the \emph{rank} of an abelian group $A$ is
\[
\operatorname{rank}A=\dim_{\mathbb{Q}}(A\otimes_{\mathbb{Z}}\mathbb{Q}).
\]
If $A$ is cyclic, then $\operatorname{rank}A=0$ if $A$ is finite and
$\operatorname{rank}A=1$ if $A$ is infinite cyclic. Indeed, if $A$ is finite
of order $d$, then for $a\in A$ and $q\in\mathbb{Q}$ we have $a\otimes
q=a\otimes d(q/d)=da\otimes(q/d)=0$, so $A\otimes_{\mathbb{Z}}\mathbb{Q}=0$;
and if $A\cong\mathbb{Z}$, then $A\otimes_{\mathbb{Z}}\mathbb{Q}%
\cong\mathbb{Z}\otimes_{\mathbb{Z}}\mathbb{Q}\cong\mathbb{Q}$, which has
dimension $1$. In particular, a cyclic group has rank at most one.

By Corollary \ref{K0}, $K_{0}(L)\cong\mathbb{Z}^{E^{0}}/\operatorname{im}%
\partial$, where $\partial:\mathbb{Z}^{\mathrm{Reg}(E)}\rightarrow
\mathbb{Z}^{E^{0}}$. Write $n=|E^{0}|$ and $m=|\mathrm{Reg}(E)|$. Since
$\mathbb{Q}$ is a flat $\mathbb{Z}$-module, tensoring the exact sequence
\[
0\rightarrow\operatorname{im}\partial\rightarrow\mathbb{Z}^{n}\rightarrow
K_{0}(L)\rightarrow0
\]
with $\mathbb{Q}$ gives an exact sequence of $\mathbb{Q}$-vector spaces
\[
0\rightarrow\operatorname{im}\partial\otimes_{\mathbb{Z}}\mathbb{Q}%
\rightarrow\mathbb{Q}^{n}\rightarrow K_{0}(L)\otimes_{\mathbb{Z}}%
\mathbb{Q}\rightarrow0.
\]
The image of $\operatorname{im}\partial\otimes_{\mathbb{Z}}\mathbb{Q}$ in
$\mathbb{Q}^{n}$ is the $\mathbb{Q}$-span of the $m$ vectors $\partial(x_{w}%
)$, $w\in\mathrm{Reg}(E)$, so it has dimension at most $m$. Hence
\[
\operatorname{rank}K_{0}(L)=n-\dim_{\mathbb{Q}}(\operatorname{im}%
\partial\otimes_{\mathbb{Z}}\mathbb{Q})\geq n-m=|E^{0}|-|\mathrm{Reg}%
(E)|=|\mathrm{Sing}(E)|.
\]
Since $K_{0}(L)$ is cyclic, its rank is at most one, and therefore
$|\mathrm{Sing}(E)|\leq1$.

Suppose $|\mathrm{Sing}(E)|=1$. Then $K_{0}(L)$ is cyclic of rank one, so
$K_{0}(L)\cong\mathbb{Z}$ with $[L]$ of infinite order. Hence the elements
$m[L]$, $m\geq0$, of $V(L)$ are pairwise distinct, and (\ref{cyclic}) gives an
isomorphism $V(L)\cong\mathbb{N}$ with $[L]\mapsto1$. For each $v\in E^{0}$,
$Lv\neq0$, so $[Lv]=m_{v}\geq1$. Since $L=\bigoplus_{v\in E^{0}}Lv$, we get
$1=\sum_{v}m_{v}$, so $E^{0}=\{v\}$ is a single vertex. If $v$ is a sink, then
$E$ has no edges and $E$ is finite. Otherwise $v$ is an infinite emitter and
every edge is a loop at $v$. Choose distinct loops $e_{1},e_{2}$ and put
$p=v-e_{1}e_{1}^{\ast}-e_{2}e_{2}^{\ast}$; $p\neq0$ since $f^{\ast}pf=v$ for
any third loop $f$. As noted before Theorem \ref{monoid}, $Lee^{\ast}\cong
Lr(e)=L$ for every loop $e$. Hence $L=Le_{1}e_{1}^{\ast}\oplus Le_{2}%
e_{2}^{\ast}\oplus Lp\cong L\oplus L\oplus Lp$, and in $V(L)\cong\mathbb{N}$
this reads $1=2+[Lp]$, which is impossible.

Therefore either $E$ is a single vertex without edges, or $\mathrm{Sing}%
(E)=\emptyset$. In the latter case $E$ is row-finite with finitely many
vertices, hence finite. In either case $E$ is a finite graph, and Theorem
\ref{HR} shows that one of its conditions holds.
\end{proof}

\begin{remark}
In the proof of Theorem \ref{finiteE0}, the case where $E$ is a single vertex
which is a sink is included in Theorem \ref{HR} (it gives $L_{K}(E)=K$). The
algebra $L_{K}(R_{\infty})$ of the graph with one vertex and infinitely many
loops is purely infinite simple and unital, and $K_{0}(L_{K}(R_{\infty}%
))\cong\mathbb{Z}$ is generated by $[1]$; nevertheless it fails the Serre
property, the module $Lp$ above being a nonzero finitely generated projective
module whose class is $-[1]$.
\end{remark}

\section{Graphs with infinitely many vertices}

Throughout this section $E^{0}$ is infinite and $L=L_{K}(E)$.

\begin{lemma}
\label{UF0}For every finite subset $F_{0}\subseteq E^{0}$, the set $U_{F_{0}%
}=\{u_{F}:F\subseteq E^{0}$ finite, $F\supseteq F_{0}\}$ is a set of local
units of $L$.
\end{lemma}

\begin{proof}
Given a finite $X\subseteq L$, choose a finite $F$ with $u_{F}x=x=xu_{F}$ for
$x\in X$ (Section 2.2). Since $u_{F}u_{F\cup F_{0}}=u_{F}=u_{F\cup F_{0}}%
u_{F}$, also $u_{F\cup F_{0}}x=x=xu_{F\cup F_{0}}$, and $u_{F\cup F_{0}}\in
U_{F_{0}}$.
\end{proof}

\begin{lemma}
\label{infinitevertex}Suppose $L$ has the Serre property. Then for all
vertices $v\neq w$ we have $[Lv]+[Lw]\leq\lbrack Lv]$ in $V(L)$. Consequently
every vertex is an infinite idempotent, and $LvL=L$ for every $v\in E^{0}$.
\end{lemma}

\begin{proof}
Let $v\neq w$ and $F_{0}=\{v,w\}$. By Lemma \ref{UF0} and Definition
\ref{SerreDef}, $Lv\cong Lu_{F_{1}}\oplus\cdots\oplus Lu_{F_{k}}$ with
$F_{i}\supseteq F_{0}$, and $k\geq1$ since $Lv\neq0$. As $Lu_{F_{1}}=Lv\oplus
Lw\oplus Lu_{F_{1}\setminus F_{0}}$, we obtain $[Lv]=[Lv]+[Lw]+c$ for some
$c\in V(L)$. Since $Lw\neq0$, $v$ is infinite. Moreover $Lw$ is isomorphic to
a direct summand of $Lv$, so $w$ lies in the trace ideal of $Lw$, which is
contained in the trace ideal $LvL$ of $Lv$. As $w$ was arbitrary (and $v\in
LvL$), $LvL$ contains all vertices, so $LvL=L$.
\end{proof}

\begin{lemma}
\label{directlyfinite}Let $v\in E^{0}$.

\begin{enumerate}
\item[(a)] If $v$ lies on a cycle without exits, then $vLv\cong K[x,x^{-1}]$;
in particular $v$ is not infinite.

\item[(b)] If $T(v)$ contains no cycle, then $vLv$ is directly finite; in
particular $v$ is not infinite.
\end{enumerate}
\end{lemma}

\begin{proof}
(a) Let $c$ be a cycle without exits based at $v$. Every vertex $u$ on $c$
emits exactly one edge $e_{u}$, so $u=e_{u}e_{u}^{\ast}$ by (CK2), and the
paths starting at $v$ are the initial segments of $ccc\cdots$. Hence, for
paths $\mu,\nu$ with $s(\mu)=s(\nu)=v$ and $r(\mu)=r(\nu)$, we have $\mu
=c^{a}\tau$, $\nu=c^{b}\tau$ for a proper initial segment $\tau$ of $c$, and
$\tau\tau^{\ast}=v$, so $\mu\nu^{\ast}=c^{a}(c^{\ast})^{b}$. Using $c^{\ast
}c=v=cc^{\ast}$, $vLv$ is spanned by $\{c^{a},(c^{\ast})^{b}\}$, and since
these elements are homogeneous of distinct degrees and nonzero, $vLv\cong
K[x,x^{-1}]$, which is directly finite.

(b) Let $H=T(v)$, a hereditary set, and let $E_{H}$ be the graph with vertex
set $H$ and edge set $s^{-1}(H)$. Since $H$ is hereditary, each vertex of $H$
has the same edges in $E_{H}$ as in $E$, so the relations of $L_{K}(E_{H})$
hold in $L$, and we obtain a graded homomorphism $L_{K}(E_{H})\rightarrow L$
which is nonzero on every vertex, hence injective by the graded uniqueness
theorem \cite{T}. Its image contains every monomial $\mu\nu^{\ast}$ with
$s(\mu)=s(\nu)=v$, so $vLv=vL_{K}(E_{H})v$. As $E_{H}$ is acyclic,
$L_{K}(E_{H})$ is locally matricial \cite{AR}. If $x,y\in vLv$ with $xy=v$,
then $v,x,y$ lie in a finite-dimensional semisimple subalgebra $B$, and $xy=v$
in the finite-dimensional algebra $vBv$ forces $yx=v$.

In both cases $vLv$ is directly finite. If $v$ were infinite, then $Lv=A\oplus
B$ with $A\cong Lv$ and $B\neq0$; writing $A=Lv^{\prime}$ with $v^{\prime}$ an
idempotent of $vLv$, $v^{\prime}\neq v$, an isomorphism $Lv\rightarrow
Lv^{\prime}$ is right multiplication by some $y\in vLv^{\prime}$ with inverse
given by some $x\in v^{\prime}Lv$, and then $yx=v$, $xy=v^{\prime}\neq v$,
contradicting direct finiteness of $vLv$.
\end{proof}

\begin{proposition}
\label{pis}If $E^{0}$ is infinite and $L_{K}(E)$ has the Serre property, then
$L_{K}(E)$ is purely infinite simple.
\end{proposition}

\begin{proof}
Let $H$ be a nonempty hereditary saturated subset and $v\in H$. By Lemma
\ref{infinitevertex}, $L=LvL\subseteq I(H)$, so $H=I(H)\cap E^{0}=E^{0}$. By
Lemma \ref{infinitevertex} every vertex is infinite, so by Lemma
\ref{directlyfinite}(a) no cycle is without exits, i.e., $E$ satisfies
Condition (L), and by Lemma \ref{directlyfinite}(b) every vertex connects to a
cycle. By \cite[Theorem 3.2.10]{AAS}, $L_{K}(E)$ is purely infinite simple.
\end{proof}

\begin{lemma}
\label{groupV}Let $L=L_{K}(E)$ be purely infinite simple and $w\in E^{0}$.
Then $G:=V(L)\setminus\{0\}$ is a group under the addition of $V(L)$,
$K_{0}(L)\cong G$, and every element of $G$ is of the form $[Lf]$ for a
nonzero idempotent $f\in wLw$.
\end{lemma}

\begin{proof}
Since $L$ is simple, $LwL=L$, so $w$ is a full idempotent and, $L$ having
local units, the functor $M\mapsto wM$ is an equivalence between the
categories of unital left $L$-modules and left $wLw$-modules \cite[Corollary
4.3]{A}. It preserves finite generation, projectivity and direct sums, so it
induces a monoid isomorphism $V(L)\cong V(wLw)$; for an idempotent $f\in wLw$
it sends $[Lf]$ to $[wLf]=[(wLw)f]$. By Theorem \ref{AGPfacts},
$V(wLw)\setminus\{0\}$ is a group and every element of it is $[(wLw)f]$ for a
nonzero idempotent $f\in wLw$. Transporting along the isomorphism gives the
statements about $G$. Finally, since $V(L)=\{0\}\sqcup G$ with $G$ a group,
the Grothendieck group of $V(L)$ is $G$.
\end{proof}

\begin{theorem}
\label{infiniteE0}Let $E$ be a graph with $E^{0}$ infinite. Then $L_{K}(E)$
has the Serre property if and only if $L_{K}(E)$ is purely infinite simple and
$K_{0}(L_{K}(E))=0$.
\end{theorem}

\begin{proof}
Let $L=L_{K}(E)$.

Suppose $L$ has the Serre property. By Proposition \ref{pis}, $L$ is purely
infinite simple, and by Lemma \ref{groupV}, $G=V(L)\setminus\{0\}$ is a group
isomorphic to $K_{0}(L)$. Denote by $0_{G}$ the neutral element of $G$ (a
\emph{nonzero} element of $V(L)$). Let $\kappa=|E^{0}|$, an infinite cardinal;
the set of finite nonempty subsets of $E^{0}$ also has cardinality $\kappa$,
so we may list it as $(F_{\alpha})_{\alpha<\kappa}$. By transfinite recursion
choose vertices $w_{F_{\alpha}}\notin F_{\alpha}\cup\{w_{F_{\beta}}%
:\beta<\alpha\}$; this is possible because the excluded set has cardinality
less than $\kappa$. Thus $w_{F}\notin F$ for every finite $F$, and $w_{F}\neq
w_{F^{\prime}}$ for $F\neq F^{\prime}$. Let $h_{F}\in G$ be the element with
$[Lu_{F}]+h_{F}=0_{G}$. By Lemma \ref{groupV} applied to $w_{F}$, there is a
nonzero idempotent $f_{F}\in w_{F}Lw_{F}$ with $[Lf_{F}]=h_{F}$. Since
$u_{F}w_{F}=0=w_{F}u_{F}$, the idempotents $u_{F}$ and $f_{F}$ are orthogonal,
so
\[
u_{F}^{\prime}:=u_{F}+f_{F}%
\]
is an idempotent with $u_{F}^{\prime}u_{F}=u_{F}=u_{F}u_{F}^{\prime}$ and
$Lu_{F}^{\prime}=Lu_{F}\oplus Lf_{F}$, so that $[Lu_{F}^{\prime}%
]=[Lu_{F}]+h_{F}=0_{G}$. The set
\[
U^{\prime}=\{u_{F}^{\prime}:F\subseteq E^{0}\text{ finite, }F\neq\emptyset\}
\]
is a set of local units of $L$: given a finite $X\subseteq L$, choose
$F\neq\emptyset$ with $u_{F}x=x=xu_{F}$ for $x\in X$; then $u_{F}^{\prime
}x=u_{F}^{\prime}u_{F}x=u_{F}x=x$ and similarly $xu_{F}^{\prime}=x$. Moreover
the elements of $U^{\prime}$ commute pairwise: $u_{F}u_{F^{\prime}}=u_{F\cap
F^{\prime}}=u_{F^{\prime}}u_{F}$; $u_{F}f_{F^{\prime}}=f_{F^{\prime}%
}=f_{F^{\prime}}u_{F}$ if $w_{F^{\prime}}\in F$ and $u_{F}f_{F^{\prime}%
}=0=f_{F^{\prime}}u_{F}$ otherwise; and for $F\neq F^{\prime}$ we have
$f_{F}f_{F^{\prime}}=0=f_{F^{\prime}}f_{F}$ because $w_{F}\neq w_{F^{\prime}}$.

Now let $P$ be a nonzero finitely generated projective left $L$-module. By the
Serre property applied to $U^{\prime}$, $P\cong Lu_{F_{1}}^{\prime}%
\oplus\cdots\oplus Lu_{F_{k}}^{\prime}$ with $k\geq1$, so $[P]=k\cdot
0_{G}=0_{G}$. Hence $G=\{0_{G}\}$ and $K_{0}(L)\cong G=0$.

Conversely, suppose $L$ is purely infinite simple and $K_{0}(L)=0$. By Lemma
\ref{groupV}, $V(L)=\{0,g\}$ with $g=g+g$. Let $U$ be any set of local units
of $L$ and $P$ a finitely generated projective left $L$-module. If $P=0$ there
is nothing to prove. Otherwise, $U$ contains a nonzero idempotent $u$ (take
$u\in U$ with $ux=x$ for some $x\neq0$), and $[Lu]=g=[P]$, so $P\cong Lu$.
Hence $L$ has the Serre property.
\end{proof}

\section{The main theorem, examples and remarks}

\begin{proof}
[Proof of Theorem \ref{main}]If $E^{0}$ is finite, then by Proposition
\ref{unitalcase} the Serre property is the classical one, and Theorem
\ref{finiteE0} shows that it holds if and only if (i) holds. If $E^{0}$ is
infinite, Theorem \ref{infiniteE0} shows that it holds if and only if (ii) holds.
\end{proof}

\begin{corollary}
\label{graphical}Let $E$ be a graph with $E^{0}$ infinite. Then $L_{K}(E)$ has
the Serre property if and only if

\begin{enumerate}
\item[(1)] the only hereditary saturated subsets of $E^{0}$ are $\emptyset$
and $E^{0}$;

\item[(2)] every cycle in $E$ has an exit, and every vertex connects to a
cycle; and

\item[(3)] the map $\partial:\mathbb{Z}^{(\mathrm{Reg}(E))}\rightarrow
\mathbb{Z}^{(E^{0})}$, $\partial(x_{w})=z_{w}-\sum_{e\in s^{-1}(w)}z_{r(e)}$,
is surjective, i.e., every basis vector $z_{v}$, $v\in E^{0}$, is a finite
integral combination of the vectors $\partial(x_{w})$, $w\in\mathrm{Reg}(E)$.
\end{enumerate}
\end{corollary}

\begin{proof}
Conditions (1) and (2) say that $L_{K}(E)$ is purely infinite simple (Section
2.1), and by Corollary \ref{K0} condition (3) says that $K_{0}(L_{K}(E))=0$.
\end{proof}

\begin{example}
\label{stableL2}Let $E$ be the graph with vertices $v_{0},v_{1},v_{2},\ldots$,
two loops at $v_{0}$ and, for each $n\geq1$, one edge from $v_{n}$ to
$v_{n-1}$:
\[
\cdots\longrightarrow v_{3}\longrightarrow v_{2}\longrightarrow v_{1}%
\longrightarrow v_{0}\circlearrowleft\circlearrowleft.
\]
A nonempty hereditary set contains $v_{0}$, and saturation then adds
$v_{1},v_{2},\ldots$ in turn, so (1) holds. The only cycles are the two loops,
each an exit for the other, and every vertex connects to $v_{0}$, so (2)
holds. Finally $\partial(x_{v_{0}})=z_{v_{0}}-2z_{v_{0}}=-z_{v_{0}}$ and
$\partial(x_{v_{n}})=z_{v_{n}}-z_{v_{n-1}}$ for $n\geq1$, so by induction on
$n$ every $z_{v_{n}}$ lies in $\operatorname{im}\partial$, and $\partial$ is
surjective. Hence $L_{K}(E)$ has the Serre property. Here $v_{0}$ is a full
idempotent with $v_{0}L_{K}(E)v_{0}\cong L(1,2)$, so $L_{K}(E)$ is Morita
equivalent to the Leavitt algebra $L(1,2)$. In fact, if $\mu_{n}$ denotes the
unique path from $v_{n}$ to $v_{0}$, then $\mu_{n}^{\ast}\mu_{n}=v_{0}$ and
$\mu_{n}\mu_{n}^{\ast}=v_{n}$ by (CK2), and the elements $\mu_{m}x\mu
_{n}^{\ast}$, $x\in v_{0}Lv_{0}$, identify $L_{K}(E)$ with the algebra
$M_{\infty}(L(1,2))$ of countably infinite matrices with finitely many nonzero
entries from $L(1,2)$.
\end{example}

\begin{example}
\label{nonexamples}Keep the infinite tail of Example \ref{stableL2}, but
change what happens at $v_{0}$.

\begin{enumerate}
\item[(a)] If $v_{0}$ is a sink, then $L_{K}(E)$ is the algebra $M_{\infty
}(K)$ of countable finitary matrices over $K$; it is not purely infinite, and
indeed $V(L_{K}(E))\cong\mathbb{N}$, so no set of local units of the form
$U_{F_{0}}$ with $|F_{0}|\geq2$ can produce the rank one module $Lv_{0}$.

\item[(b)] If $v_{0}$ carries one loop, then $L_{K}(E)\cong M_{\infty
}(K[x,x^{-1}])$, which again is not purely infinite.

\item[(c)] If $v_{0}$ carries $n+1\geq3$ loops, then $L_{K}(E)\cong M_{\infty
}(L(1,n+1))$ is purely infinite simple, but $K_{0}(L_{K}(E))\cong%
\mathbb{Z}/n\mathbb{Z}\neq0$.
\end{enumerate}

\noindent In all three cases $L_{K}(E)$ fails the Serre property, although the
corresponding unital algebras $K$, $K[x,x^{-1}]$ and $L(1,n+1)$ have it by
Theorem \ref{HR}. In particular, the Serre property is not a Morita invariant;
this is already visible in the unital case, since $K$ has it while $M_{2}(K)$
does not.
\end{example}

\begin{remark}
Theorem \ref{main} shows that, in the non-unital case, only the case $n=1$ of
Theorem \ref{HR} survives: the condition $(K_{0},[1])\cong(\mathbb{Z}%
/n\mathbb{Z},\bar{1})$ is replaced by $K_{0}=0$. Heuristically, an identity
element forces every set of local units to contain $1$ and so fixes the
distinguished class $[1]$, whereas without an identity one can build a set of
local units out of idempotents whose $K_{0}$-classes are arbitrary; this is
exactly the construction of $U^{\prime}$ in the proof of Theorem
\ref{infiniteE0}.
\end{remark}

\begin{remark}
For finite graphs, the purely infinite simple Leavitt path algebras with
$K_{0}=0$ are, by the work of Abrams, Louly, Pardo and Smith \cite{ALPS},
isomorphic either to $L(1,2)$ or to the Leavitt path algebra $L_{2-}$ of the
Cuntz splice of the rose with two petals, according to the sign of
$\det(I-A_{E}^{t})$; whether $L(1,2)\cong L_{2-}$ is a well-known open
problem. Both have the Serre property by Theorem \ref{HR}, and so, by Theorem
\ref{infiniteE0}, do the algebras obtained from them by attaching an infinite
tail as in Example \ref{stableL2}.
\end{remark}

\subsection*{Acknowledgement}

The author used the AI assistant Claude Opus 5.5 (Anthropic) in the
preparation of this paper; the author takes full responsibility for its contents.

\subsection*{Disclosure statement}

No potential conflict of interest was reported by the author.

\subsection*{Funding}

The author received no specific funding for this work.

\end{document}